\documentclass[11pt,oneside,reqno]{amsart}
\usepackage[letterpaper,textwidth=154mm,textheight=222mm,centering]{geometry}
\usepackage{amsmath,amssymb,amsthm}
\usepackage[hidelinks,bookmarksnumbered]{hyperref}
\hypersetup{pdftitle={A Linear Upper Bound in Paz’s Length Conjecture},
 pdfauthor={Igor Vorotnikov, Nikita Glebskii, Alina Shipova, Igor Afanasev},pdfsubject={Matrix algebras and word length}}
\newtheorem{theorem}{Theorem}[section]
\newtheorem{proposition}[theorem]{Proposition}
\newtheorem{lemma}[theorem]{Lemma}
\newtheorem{corollary}[theorem]{Corollary}
\theoremstyle{definition}

\theoremstyle{remark}

\numberwithin{equation}{section}
\DeclareMathOperator{\rk}{rank}
\DeclareMathOperator{\tr}{tr}
\DeclareMathOperator{\Span}{span}
\DeclareMathOperator{\End}{End}
\DeclareMathOperator{\im}{im}
\DeclareMathOperator{\Hom}{Hom}
\newcommand{\Mat}{\mathcal M}
\newcommand{\id}{\mathrm{id}}
\allowdisplaybreaks[1]
\makeatletter
\let\amssetauthors\@setauthors
\renewcommand{\@setauthors}{%
  \begingroup\let\MakeUppercase\@firstofone\amssetauthors\endgroup}
\makeatother
\title{A Linear Upper Bound in Paz's Length Conjecture}
\author[I. Vorotnikov]{Igor Vorotnikov\textsuperscript{1}}
\author[N. Glebskii]{Nikita Glebskii\textsuperscript{2}}
\author[A. Shipova]{Alina Shipova\textsuperscript{1}}
\author[I. Afanasev]{Igor Afanasev\textsuperscript{2}}
\dedicatory{\normalfont\footnotesize
  \textsuperscript{1}\,HSE University\qquad
  \textsuperscript{2}\,ITMO University}
\date{}

\begin{document}
\begin{abstract}
Let $S$ generate the full matrix algebra $M_n(F)$ over an arbitrary
field. Its length $\ell(S)$ is the least $k$ such that products of at
most $k$ elements of $S$, including the empty product, span $M_n(F)$.
We prove that $\ell(S)\le (3/\sqrt{2})n-2$. We also prove the sharp
bound $\ell(S)\le 2n-2$ for $n\le 33$ and for odd $n\le 43$.
The linear coefficient comes from comparing two estimates for the
growth of the word spaces. A repeated minimum for right multiplication
induces a cyclic action of the generators on a quotient. Counting
extensions of normal words in its simple factors gives a lower bound
for growth over an entire interval. Two constructions of generating
pairs then convert the asymptotic bound into finite estimates involving
the maximal degree of a minimal polynomial in the first word space.
The three upper bounds have been verified in Lean~4.
\end{abstract}
\maketitle

\section{Introduction}\label{sec:intro}

Let $F$ be a field and $n\ge 1$. For a subset $S$ of $M_n(F)$ define
\[
  W_k(S)=\Span_F\{A_1\cdots A_j:0\le j\le k,\ A_i\in S\},
  \qquad W_0(S)=FI .
\]
Here and throughout, generation is as a unital algebra. If $S$
generates $M_n(F)$, then
\[
  \ell(S)=\min\{k\ge0:W_k(S)=M_n(F)\}
\]
is finite. In fact, equality of two consecutive spaces forces the
filtration to stabilize, so $\ell(S)\le n^2-1$. The length problem
asks how long strict growth can persist when these spaces arise from
matrix products.

\begin{theorem}\label{thm:main}
For every field $F$, every positive integer $n$, and every generating
set $S\subseteq M_n(F)$, one has
\begin{equation}\label{eq:main}
                 \ell(S)\le \frac{3}{\sqrt{2}}\,n-2.
\end{equation}
Furthermore,
\begin{equation}\label{eq:sharp}
                 \ell(S)\le 2n-2
\end{equation}
whenever $n\le 33$ or $n$ is odd and $n\le 43$.
\end{theorem}

Paz~\cite{paz1984} conjectured that \eqref{eq:sharp} holds for every
$n$. The example of Laffey~\cite[p.~131]{laffey1986} shows that the
coefficient and the constant term in that conjecture are sharp.
Theorem~\ref{thm:main} gives a uniform linear bound with coefficient
$3/\sqrt{2}\simeq 2.12132$ and determines the maximum length in the
two stated ranges.

\subsection{Previous results}
Paz~\cite{paz1984} obtained a quadratic upper bound. Pappacena
\cite{pappacena1997} reduced the order of growth to $O(n^{3/2})$,
and Shitov~\cite[Theorem~3]{shitov2019} proved
$\ell(S)\le 2n\log_2 n+4n-4$. For $n>1$, Sprung
\cite[Theorem~A]{sprung2026} obtained the estimate
\[
       \ell(S)\le 2n\log_2 n-2n\log_2\log_2 n+5n .
\]

The sharp bound is known under several restrictions on the generators.
Freedman, Gupta and Guralnick~\cite[Theorem~3.7(b)]{freedman1997}
proved it when one generator has $n$ distinct eigenvalues.
Guterman, Laffey, Markova and {\v S}migoc~\cite{guterman2018}
established it in the presence of a nonderogatory matrix, that is,
a matrix whose minimal polynomial has degree $n$.
For pairs of complex matrices, the bound was proved through order
five by Longstaff, Niemeyer and Panaia~\cite{longstaff2006} and
in order six by Lambrou and Longstaff~\cite{lambrou2009}.
Shitov~\cite{shitov2025} proved it through order seven over arbitrary
fields, even for families generating proper subalgebras. The algebra
itself also matters. For instance, Markova~\cite{markova2005} showed
that the maximum length for the algebra of all upper-triangular
matrices of order $n$ is $n-1$.

A related problem asks when words of \emph{exactly} one length span
the full algebra. This question arises in the quantum version of
Wielandt's inequality studied by Sanz, P{\'e}rez-Garc{\'i}a, Wolf and
Cirac~\cite{sanz2010} and by Micha{\l}ek and Shitov~\cite{michalek2019}.
If words of some positive length span $M_n(F)$, Shitov~\cite{shitov2026}
proved that words of every length at least $n^2+2n-3$ do so.
In the present problem one may adjoin $I$ to $S$ without changing
any $W_j(S)$. This operation lets us pad a shorter product to length
$j$, a step that need not be available for the original alphabet.

\subsection{An extremal pair}
For completeness, we give the lower bound $2n-2$ using a shift
and a matrix unit. For $n\ge2$ put
\[
            J=\sum_{i=1}^{n-1}E_{i,i+1},\qquad R=E_{n,1}.
\]
Then $J^aRJ^b=E_{n-a,1+b}$ for $0\le a,b<n$.
These products of length at most $2n-2$ give every matrix unit
except $E_{1,n}$, which equals $J^{n-1}$. On the other hand,
every word of length at most $2n-3$ has equal entries in positions
$(1,n-1)$ and $(2,n)$. This holds for powers of $J$, and the two
entries vanish for words containing $R$ because $RJ^aR$ is zero
unless $a=n-1$, when it equals $R$. Thus $\ell(\{J,R\})=2n-2$.
In particular the maximum length is determined exactly in both
ranges of \eqref{eq:sharp}.

\subsection{Reduction to an algebraically closed field}
For any extension $K/F$, identify $M_n(F)$ with its image in
$M_n(K)$. The $K$-span of the words of length at most $j$ is the
scalar extension of $W_j(S)$. Its dimension is unchanged, as is seen
by taking a basis of words and a nonzero minor of their coordinate
matrix. Thus generation and length are unchanged. We take $K$ to be
an algebraic closure of $F$ and write
\[
 \Mat=M_n(K),\quad V=\Span_K(S\cup\{I\}),\quad L_j=V^j,
\]
and denote the dimensions and their increments by
\[
 X_j=\dim_K L_j,\quad w_j=X_j-X_{j-1}\quad(j\ge1),
\]
with $L_0=KI$. The product of subspaces denotes the span of all
products. In particular $L_aL_b=L_{a+b}$. We set $\ell=\ell(S)$.
An ordered basis $A=(A_a)_{a\in\Lambda}$ of $V$ containing $I$ gives
a finite alphabet with the same word spaces, even when $S$ is infinite.

\subsection{Structure of the proof}
The first objective is
\begin{equation}\label{eq:preliminary}
               2(\ell-1)^2<9n^2\qquad(n\ge2).
\end{equation}
For a proposed value of $\ell$, the increments $w_j$ have a total
of $n^2-1$. A small increment forces repeated values in a table
of minimum dimensions associated with right multiplication by $V$.
The repetitions give a sequence of nested subspaces. We show that
either each transition adds at least $n$ dimensions, or a large
irreducible representation satisfies a prescribed collection of
relations. In the latter case we use its normal words to estimate
several consecutive increments of $X_j$. At the midpoint of the
resulting interval these estimates are incompatible with
$2(\ell-1)^2\ge9n^2$.

Sections~\ref{sec:tools}--\ref{sec:area} prove \eqref{eq:preliminary}.
The difference between the additive constants in \eqref{eq:preliminary}
and \eqref{eq:main} is significant in small orders. In
Section~\ref{sec:degree} we show that if \eqref{eq:sharp} fails, then
the maximal degree $D$ of a minimal polynomial in $V$ is at most
$n/2$. Section~\ref{sec:transfer} uses pairs of arbitrarily large order
to exploit this restriction. The resulting two inequalities, one
depending on $\lceil n/D\rceil$ and one on $\lceil\ell/(D-1)\rceil$,
give the theorem in Section~\ref{sec:conclusion}.

\section{Normal words and ranks of block matrices}\label{sec:tools}

\subsection{Normal words}
Order words first by length and then lexicographically. For a tuple
$B=(B_a)_{a\in\Lambda}$ of $b\times b$ matrices over a field $\Omega$,
call a word \emph{normal} if its evaluation at $B$ is outside the
$\Omega$-span of evaluations of earlier words. Normal words give a
basis adapted to the word filtration. In particular, if $B$ generates
$M_b(\Omega)$, there are exactly $b^2$ normal words. Every contiguous
factor of a normal word is normal, since replacing a factor by earlier
words gives earlier words in the same context. For every nonempty
word $v$, the characteristic polynomial of $v(B)$ expresses
$v(B)^b$ in terms of lower powers. Thus $v^b$ is never normal.

Khrystik~\cite{khrystik2026} studies how the number of distinct
factors of a finite word constrains the powers it can contain and
applies this relation to the length of associative algebras.
For our purposes we need a count for a whole family of words,
including families obtained by deleting initial letters.

\begin{lemma}\label{lem:language}
Let $\mathcal N$ be a set of words over $\Lambda$, closed under
contiguous factors. Suppose it contains at most $j$ words of length
$j\ge1$ and contains no $b$-th power of a nonempty word, where
$b\ge1$. Then
\[
           |\mathcal N|\le (b+2)j
                       \left(\sum_{a=0}^{j}|\Lambda|^a\right)^2 .
\]
\end{lemma}
\begin{proof}
If there are no words of length $j$ the assertion follows at once.
Otherwise let $p_i$ count distinct prefixes of length $i$ of the
words of length $j$. Since $1=p_0\le\cdots\le p_j\le j$, there is
an $i<j$ with $p_i=p_{i+1}$. In every length-$j$ window the first
$i$ letters therefore determine the next letter. Sliding the window
one place at a time determines the word up to its last $j$ letters
from its length and its first $j$ letters.

A word of length at least $(b+2)j$ would have two equal length-$j$
windows among those starting at positions $0,\ldots,j$. If the
distance between them is $a$, then $1\le a\le j$. Comparing the two
windows and successively moving both starting positions one place
to the right forces agreement for at least $ba$ letters, since
there is still room for a full window at each comparison. The word
therefore contains $b$ successive copies of a block of length $a$.
This is impossible. There are at most $(b+2)j$ choices for the
length, and recording the two ends of length at most $j$ gives the
claimed bound.
\end{proof}

\subsection{An eventual rank formula}
We give a proof of the form of the noncommutative rank formula needed
here. The proof uses a semilinear map to establish the divisibility
of the maximum rank of a block matrix by the number of block rows.
The same map will control the dimensions of simple factors in
Section~\ref{sec:action}.

\begin{theorem}\label{thm:block}
Let $U,W$ be finite-dimensional spaces over an infinite field $k$,
and let $\mathcal B\subseteq\Hom_k(U,W)$ be a linear subspace. Write
$\mathcal B Z=\sum_{B\in\mathcal B}B(Z)$ and put
\[
             \delta=\max_{Z\subseteq U}(\dim Z-\dim\mathcal B Z),
\]
where the maximum is over subspaces. For every sufficiently large
integer $q$ the maximum rank of a $q\times q$ block matrix with
entries in $\mathcal B$, acting from $U^q$ to $W^q$, equals
$q(\dim U-\delta)$.
\end{theorem}

\begin{proof}
Choose a spanning tuple $B_1,\ldots,B_v$ of $\mathcal B$ and take
independent variables $y_{aij}$ for $1\le a\le v$ and $0\le i,j<q$.
Adjoin a further variable $z$ and put $E=k(y_{aij},z)$. Define
\[
   (Y_a)_{ij}=z^{[j<i]}y_{aij},\qquad
   (\mathcal R x)_j=\sum_{a,i}(Y_a)_{ij}B_a x_i ,
\]
where the exponent is $1$ when $j<i$ and $0$ otherwise. The
coefficients $(Y_a)_{ij}$ are algebraically independent over $k(z)$.
Consequently $\mathcal R$ has the maximum rank, by the minor criterion
and infinitude of $k$. All spaces in this calculation are extended
to $E$.

Let $\sigma$ fix $k(z)$ and advance both indices of the variables
$y_{aij}$ by one modulo $q$. On each direct sum use the
$\sigma$-semilinear map
\[
         (Tx)_{i+1}=z^{[i=q-1]}\sigma(x_i)
           \qquad\text{(indices modulo \(q\))}.
\]
Here $\sigma$ acts on coordinates in a basis over $k$. The wrap
factors in $Y_a$ give $\mathcal R T=T\mathcal R$, and $T^q=z\id$.
On any invariant subspace, or invariant subquotient, of dimension $d$
let $D$ denote the matrix of the semilinear map. Then
\[
 D\,\sigma(D)\cdots\sigma^{q-1}(D)=z I_d.
\]
Taking determinants and the order at $z=0$ gives
$q\,\operatorname{ord}_{z=0}\det D=d$, since $\sigma$ preserves
this order. In particular the nullity $\nu$ of $\mathcal R$ is
divisible by $q$.

For any $Z\subseteq U$, the image of $Z^q$ lies in $(\mathcal B Z)^q$,
so $\nu\ge q\delta$. To bound $\nu$ in the other direction, take a
generic vector $x$ in the kernel, using $\nu$ independent parameters
as coordinates in an $E$-basis. Over the resulting rational function
field let $Z$ be the span of its $q$ components, $a=\dim Z$,
$b=\dim\mathcal B Z$ and $d=\dim U$. Then $a-b\le\delta$.
Indeed a basis of $Z$ may be specialized over $k$ while preserving
both ranks, by avoiding finitely many zeros and poles of minors.

There are at most $ad+a(q-a)$ independent coordinates in $x$ over
$k(z)$, by choosing $a$ independent components and expressing the
others in this basis. With $x$ fixed, the equations
$\mathcal R x=0$ impose $qb$ independent linear conditions on the
$N=vq^2$ coefficients of the $Y_a$. Each output component has image
$\mathcal B Z$, and distinct components use disjoint variables.
Solving for $qb$ entries over $k(z,x)$ leaves at most $N-qb$
independent entries. The coefficients together with $x$ recover all $\nu$ parameters,
so counting transcendence degrees over $k(z)$ gives
\[
    N+\nu\le ad+a(q-a)+N-qb,\qquad
    \nu\le q\delta+a(d-a).
\]
For $q>d^2$, divisibility of $\nu$ forces $\nu=q\delta$.
\end{proof}

\section{Minimizing pairs and repeated values}\label{sec:cuts}

For subspaces $P,R\subseteq\Mat$ put
\[
  \eta(P,R)=\min_{U\subseteq R}\bigl(\dim(UV+P)-\dim U\bigr),
  \qquad \rho(i,s)=\eta(L_i,L_s).
\]
The minimum is equivalently taken over pairs $(U,Z)$ with
$U\subseteq R$ and $UV+P\subseteq Z$, with objective
$\dim Z-\dim U$. At a minimum $Z=UV+P$. We shall use the least
and the greatest minimizing pairs in the componentwise inclusion
order. Both exist, since sums and intersections of minimizing
pairs are minimizing by the dimension formula.

The function $\eta$ is increasing in its first argument and decreasing
in its second, both in the weak sense. For $P\subseteq P'$ and
$R\subseteq R'$ it satisfies
\begin{equation}\label{eq:submod}
  \eta(P,R)+\eta(P',R')\le\eta(P',R)+\eta(P,R').
\end{equation}
Indeed, intersect and add minimizing pairs from the right-hand side.
Applying the same operations to minimizers on the left shows that
the least pairs are nested as both constraints increase, and likewise
for the greatest pairs. In particular an equality of two rows of
$\rho$ persists in all later columns, and an equality of two columns
persists in all earlier rows.

For $s<\ell$ one has $\rho(0,s)=1$. The zero input gives the upper
bound. Equality to zero would give $I\in U=UV\subseteq L_s$, which
would imply $U=\Mat$. Other useful bounds, obtained with inputs
$L_{s-1}$ and $L_s$, respectively, are
\begin{equation}\label{eq:cutjump}
  \rho(s,s)\le w_s\quad(s\ge1),\qquad
  \rho(i,s)\le w_{s+1}\quad(i\le s+1).
\end{equation}

\begin{lemma}\label{lem:transport}
Let $(U,Z)$ and $(U',Z')$ be minimizing pairs for $(P,R)$ and
$(P',R')$, respectively. If $A\in\Mat$ satisfies $A U\subseteq R'$ and $AP\subseteq Z'$,
then
\[
                     AU\subseteq U',\qquad AZ\subseteq Z'
\]
provided the first pair is least or the second pair is greatest.
\end{lemma}
\begin{proof}
Write $A^{-1}$ for inverse image under left multiplication.
The pairs
\[
 (U\cap A^{-1}U', Z\cap A^{-1}Z'),\qquad (U'+AU,Z'+AZ)
\]
are feasible for the respective constraints because left and right
multiplication commute. The sum of their objectives is unchanged,
by rank-nullity for $(x,y)\mapsto Ax+y$ on the two direct sums.
Both pairs therefore minimize. Either extremality assumption gives
the inclusions.
\end{proof}

\begin{lemma}\label{lem:propagation}
If $a<b$ and $\rho(a,b)=\rho(a+1,b)$, then
\[
   \rho(j,s)=\rho(a,s)\qquad
     (s\ge b,\ a\le j\le a+1+s-b).
\]
\end{lemma}
\begin{proof}
Let $(U_s,Z_s)$ be greatest at $(L_a,L_s)$. The row equality
persists by \eqref{eq:submod}, so a minimizing pair for $(L_{a+1},L_s)$
also minimizes for $(L_a,L_s)$. Hence $L_{a+1}\subseteq Z_s$.
Lemma~\ref{lem:transport} applied to consecutive columns gives
$VZ_s\subseteq Z_{s+1}$ because $VU_s\subseteq L_{s+1}$ and
$VL_a=L_{a+1}\subseteq Z_{s+1}$. Therefore
$L_{a+1+s-b}\subseteq Z_s$, as required.
\end{proof}

We next describe the consequence of two repetitions in the table.
Suppose
\begin{equation}\label{eq:repetition}
 \begin{gathered}
  i<k\le s,\quad s+1<\ell,\qquad
  \rho(i,k)=\rho(i+1,k),\quad \rho(i,s)=\rho(i,s+1)=h<n,\\
  c=i+s-k+1,\qquad m=\min\{j:\rho(j,s)=h\}.
 \end{gathered}
\end{equation}
Then $m\le i<c\le s$, and
\begin{equation}\label{eq:rectangle}
      \rho(j,s)=\rho(j,s+1)=h\qquad(m\le j\le c).
\end{equation}
Indeed, apply Lemma~\ref{lem:propagation} at $(i,k)$ and use
monotonicity and \eqref{eq:submod}. Moreover, the entries of column
$s$ increase strictly through row $m$, so $m<h$. For if rows $a,a+1$
coincided for some $a<m$, the equality would extend to row $a+2$
in column $s+1$ by propagation. As long as the new row is at most
$m$, it has the same value in the two columns by \eqref{eq:submod}.
Repeating the argument forces equality from $a$ to $m$ in column
$s$, contrary to the definition of $m$.

For $m\le j\le c$ take the least pairs $(U_j,Z_j)$ for
$(L_j,L_{s+1})$. They are nested and contained in a common minimizing
pair $(U_*,Z_*)$ for $(L_c,L_s)$, since this pair minimizes for each
of these constraints by \eqref{eq:rectangle}. In particular
$U_j\subseteq L_s$. For $m\le j<c$, Lemma~\ref{lem:transport} gives
\begin{equation}\label{eq:leftmove}
      VU_j\subseteq U_{j+1},\qquad VZ_j\subseteq Z_{j+1}.
\end{equation}
The equality of the objectives gives
$\dim U_{j+1}/U_j=\dim Z_{j+1}/Z_j$. We will bound from below
the rank of the map between these two quotients induced by $I$.

\section{The action on a quotient and the rank of a transition}\label{sec:action}

Fix the data in \eqref{eq:repetition} and a row $m\le j<c$.
Write $U=U_j$, $Z=Z_j$, $U'=U_{j+1}$ and $Z'=Z_{j+1}$.
Number the letters so that $A_1=I$. For each letter define
\[
      R_a\colon U'/U\longrightarrow Z'/Z,\qquad
                   x+U\longmapsto xA_a+Z .
\]
These maps are well defined by feasibility. We shall relate $\rk R_1$
to the orders of the simple factors of a second family of maps,
obtained by multiplying on the left.

\subsection{The quotient construction}
Let $q$ be a sufficiently large prime. Use the field $E$, matrices
$Y_a$, automorphism $\sigma$ and shift $T$ in the proof of
Theorem~\ref{thm:block}, with $k=K$. For a subspace $P\subseteq\Mat$
write $P^{[q]}$ for $q$ copies after extension to $E$, arranged as a
row of $n\times n$ blocks. Right multiplication by
\[
                G=\sum_a Y_a\otimes A_a
\]
is invertible, as seen by setting $Y_1=I_q$ and the other coefficients
to zero. It commutes with $T$. For $0\le r\le c$ the image of
$L_r^{[q]}$ in the quotient by $L_{s+1}^{[q]}G$ has dimension
\begin{equation}\label{eq:image}
 \dim_E\bigl((L_r^{[q]}+L_{s+1}^{[q]}G)/L_{s+1}^{[q]}G\bigr)
                  =q\rho(r,s+1).
\end{equation}
Indeed, apply Theorem~\ref{thm:block} to the space of maps
$x\mapsto xA+L_r$ from $L_{s+1}$ to $\Mat/L_r$, for $A\in V$.
The maximum deficiency is $X_r-\rho(r,s+1)$, so the generic rank
is $q(X_{s+1}-X_r+\rho(r,s+1))$. Subtracting
$qX_{s+1}$ and adding $qX_r$ gives \eqref{eq:image}.
One choice of $q$ works for all the finitely many indices.

For any minimizing pair $(U_0,Z_0)$ in the rectangle
\eqref{eq:rectangle}, the space
\[
                      Z_0^{[q]}/U_0^{[q]}G
\]
has dimension $qh$. Its projection to the quotient by
$L_{s+1}^{[q]}G$ contains the image of $L_m^{[q]}$, of dimension $qh$
by \eqref{eq:image}. The projection is therefore an isomorphism onto
this common image, which we denote by $H$. This holds also for
$(U_*,Z_*)$. Write $\pi$ for the ambient quotient map.

By \eqref{eq:leftmove}, multiplication on the left by $A_a$ takes
$Z^{[q]}$ to $(Z')^{[q]}$ and $U^{[q]}G$ to $(U')^{[q]}G$.
Using the identifications with $H$ gives operators $\Phi_a$ on $H$.
The same action can be computed on representatives in $Z_*^{[q]}$.
In fact, any such representative is congruent to one in $Z^{[q]}$
modulo $U_*^{[q]}G$, and $VU_*\subseteq L_{s+1}$.
Consequently
\[
       \Phi_a\pi(x)=\pi(A_ax)\qquad(x\in Z_*^{[q]}).
\]
In particular the shift descends to $H$, commutes with the $\Phi_a$,
and satisfies $T^q=z\id$. With $C=\pi(L_0^{[q]})$ one obtains
\begin{equation}\label{eq:orbit}
 H_r:=\sum_{|w|\le r}w(\Phi)C=\pi(L_r^{[q]}),\qquad
 \dim_E H_r=q\rho(r,s+1)\quad(0\le r\le c).
\end{equation}
Indeed, through length $c$ all intermediate words at $A$ belong
to $L_c\subseteq Z_*$. Evaluating them on rows with $I$ in one block position and zeros elsewhere
gives the spanning vectors of the right-hand side. This also shows
that every polynomial relation over $K$ of degree at most $c$ on $A$
annihilates $C$ at $\Phi$. The first full orbit is $H_m$, since the
columns agree through row $m$. The subspace $C$ is $T$-stable.

\subsection{Simple factors}
Let $\Omega$ be an algebraic closure of $E$. A simple factor of $\Phi$
means an irreducible subquotient in a composition series for the
tuple on $H\otimes_E\Omega$. Its dimension will be called its order.
In a basis of the factor the induced matrices $B_a$ generate the full
matrix algebra over $\Omega$. This is the algebra form of Burnside's
irreducibility theorem~\cite{burnside1905}. We recall the argument.
If a unital
algebra acts irreducibly on $W$ over an algebraically closed field,
every commuting operator is scalar by considering an eigenspace.
For a basis $v_1,\ldots,v_b$ of $W$, the image of
$X\mapsto(Xv_1,\ldots,Xv_b)$ is a submodule of $W^b$. A proper
submodule is killed by a nonzero module map $W^b\to W$, since
$W^b$ is a sum of copies of a simple module. Such a map is a scalar
combination of the coordinate projections. Evaluating at the identity
would contradict independence of the $v_i$. Thus every endomorphism
occurs. Also every polynomial relation of $\Phi$ over $K$ holds on $B$.

\begin{lemma}\label{lem:smallfactor}
If every simple factor has order less than $q$, then every one
has order at most $h$.
\end{lemma}
\begin{proof}
Filter $H$ over $E$ by subspaces stable both under the letters and
under $T$, with successive sections admitting no proper nonzero such
subspace. Each section has dimension $a q$, $1\le a\le h$, by the
determinant calculation in Theorem~\ref{thm:block}. In one section
choose a minimal nonzero $E$-subspace $W$ invariant under the letters.
The sum of $T^i W$ for $0\le i<q$ is the whole section. Each summand
is simple for the letters alone, and the sum is a direct sum of a
subcollection, by successively adjoining summands.

All absolute simple factors of $W$ have the same dimension.
Here are details that also apply to inseparable extensions.
The $E$-algebra $\mathcal A$ generated on $W$ is simple. Indeed,
the regular left module embeds into $W^{\dim W}$ by evaluation
on a basis. It is thus a direct sum of copies of $W$. A proper
two-sided ideal annihilates the nonzero quotient of the regular
module, hence annihilates a copy of the faithful module $W$.
It is zero. Thus on each absolute simple factor, restriction to
$\mathcal A$ is faithful, and the $\Omega$-span of its image is
the full matrix algebra.

For $r\ge1$ consider the multilinear polynomial
\[
 \mathcal F_r=\sum_{\tau\in\mathfrak S_r}\operatorname{sgn}(\tau)
       y_0x_{\tau(1)}y_1\cdots x_{\tau(r)}y_r .
\]
It vanishes on matrices of order $b$ if $b^2<r$, by alternation.
If $r\le b^2$, choose distinct matrix units $x_i=E_{u_i v_i}$
and put $y_0=E_{a u_1}$, $y_i=E_{v_i u_{i+1}}$ for $1\le i<r$,
$y_r=E_{v_r d}$. Only the identity permutation contributes, giving
$E_{ad}$. These arguments hold in every characteristic. If two
absolute factors had different orders, taking $r$ one more than the
smaller order squared would give an identity on $\mathcal A$ by
faithfulness on the smaller factor. By multilinearity it would hold
on the full matrix algebra of the larger factor, a contradiction.

The same orders occur for $T^iW$, since this is a semilinear change
of representation and $\sigma$ extends to $\Omega$. The multiset of simple factors is independent of the composition
series, so we may compute it by refining this filtration after scalar
extension. Hence the common order $b$ divides $aq$. Since $q$ is prime and $b<q$, we have
$b\mid a$, proving the assertion.
\end{proof}

\subsection{A rank bound from the generic pencil}
\begin{proposition}\label{prop:transition}
For all sufficiently large primes $q$ the construction above has the
following property. If every simple factor has order less than $q$, then
\begin{equation}\label{eq:transition}
      \rk R_1=\dim(U'+Z)-\dim Z\ \ge n .
\end{equation}
\end{proposition}

\begin{proof}
We use the following three steps. Small factors give a polynomial
identity on the quotient. This identity forces two pencils to be
singular at a common parameter. A dimension count then identifies a
square subquotient of the second pencil.

\smallskip
\noindent\emph{The polynomial identity.}
By Lemma~\ref{lem:smallfactor} the absolute factors have order
at most $h<n$. Put $r=(n-1)^2+1$. Since the tuple $A$ generates
$\Mat$, we may replace the variables of $\mathcal F_r$ by polynomials
over $K$ in the letters so that evaluation at $A$ gives any prescribed
matrix unit. Adding the substitutions for the diagonal units gives
a polynomial $f$ with $f(A)=I$ and $f(\Phi)$ zero on every absolute
simple factor. It follows that $f(\Phi)^{qh}=0$, by applying it to a
composition series. For every $P\in\Mat$ there is therefore a
polynomial $f_P$ with
\begin{equation}\label{eq:separate}
                f_P(A)=P,\qquad f_P(\Phi)=0.
\end{equation}
Indeed, multiply $f^{qh}$ on the left by a polynomial representing $P$.
The vanishing descends to $E$ by injectivity of scalar extension.

\smallskip
\noindent\emph{A common singularity.}
Put $G(t)=tI_{nq}-G$, $Z_1(t)=tI_q-Y_1$ and $Z_a(t)=-Y_a$ for
$a\ne1$. In fixed bases of the two quotients define
\[
             \Delta(t)=\det\left(\sum_a Z_a(t)^{\mathsf T}
                                      \otimes R_a\right).
\]
The transpose occurs because multiplication on the right acts on
rows of blocks. The determinant is nonzero as a polynomial.
Indeed, at $G$ the induced map from $(U'/U)^{[q]}$ to
$(Z'/Z)^{[q]}$ is injective, because
$Z^{[q]}\cap (U')^{[q]}G=U^{[q]}G$ by the isomorphisms defining $H$.
It is square, and replacement of $G$ by $G(t)$ is an invertible
change of the independent coefficients over $K(z,t)$.

We claim that $\Delta(\lambda)=0$ at every eigenvalue $\lambda$ of
$G$ in $\Omega$. Suppose otherwise. The substitution $Y_1\mapsto tI_q-Y_1$, $Y_a\mapsto-Y_a$
for $a\ne1$ defines an automorphism of $E(t)$ over $K(z,t)$.
It takes the quotient construction and \eqref{eq:separate} to
their counterparts for $G(t)$, since the coefficients of $f_P$
belong to $K$. There is a concrete rule for computing the resulting
action. After multiplying a representative in $Z^{[q]}$ on the left
by a letter, the result lies in $(Z')^{[q]}$. Subtract $D G(t)$ to
bring it back into $Z^{[q]}$, taking $D$ in $q$ copies of a fixed
complement of $U$ in $U'$. The system for $D$ has determinant
$\Delta(t)$ up to a nonzero scalar. Hence if the input is regular at
$\lambda$, the correction is regular there too. Starting with any
$x\in L_0^{[q]}$ constant in $t$, induction on words, followed by
linearity and \eqref{eq:separate}, gives
\[
        P x-D_P(t)G(t)\in U^{[q]}G(t),
         \qquad D_P(t)\ \text{regular at }\lambda .
\]
Here and in the next calculation the spaces are extended to the
indicated function field. The correction terms accumulate on the
right because left and right multiplication commute.

Let $B_0\ne0$ be the coefficient of the highest pole of $G(t)^{-1}$
at $\lambda$. It exists since $G(\lambda)$ is singular. Then
$B_0 G(\lambda)=G(\lambda)B_0=0$. Multiplying the last inclusion
by $G(t)^{-1}$ and taking the leading pole coefficient gives
\begin{equation}\label{eq:pole}
                    P x B_0\in U^{[q]}
                   \qquad(P\in\Mat)
\end{equation}
over $\Omega$. This uses only the constant linear equations defining
$U$.

Every nonzero left eigenvector of $G$ has blocks spanning the whole
space of rows of length $n$, provided $q>n^2+1$. Indeed, if their
span has dimension $a<n$, its images under right multiplication by
the letters span a space of dimension at least $a+1$, by generation
and $I\in V$. Over $K(z)$ the entries of the eigenvector have
transcendence degree at most $an+a(q-a)$, by choosing independent
blocks. With these entries and $\lambda$ fixed the eigenvector equations
impose at least $q(a+1)$ independent linear conditions on the
$N=|\Lambda|q^2$ independent entries of the $Y_a$. It would follow that
\[
       N\le an+a(q-a)+1+N-q(a+1)<N .
\]
Now take $x$ to select a nonzero block row of $B_0$. The blocks of
a nonzero row of $xB_0$ span all rows by this argument.
Using matrix units for $P$ in \eqref{eq:pole} places these rows
in any desired position with all other rows zero. This forces
$U=\Mat$, contrary to $U\subseteq L_s\ne\Mat$. The claim follows.

\smallskip
\noindent\emph{The rank of the coefficient of the identity.}
Fix an eigenvalue $\lambda$ of $G$ and write $Z_a^\circ=Z_a(\lambda)$.
The tuple of matrices $Z_a^\circ$ has transcendence degree at least
$N-1$ over $K(z)$, since adjoining $\lambda$ recovers all the $Y_a$.
The two matrices
\begin{equation}\label{eq:twopencils}
      \sum_a (Z_a^\circ)^{\mathsf T}\otimes A_a^{\mathsf T},
       \qquad \sum_a (Z_a^\circ)^{\mathsf T}\otimes R_a
\end{equation}
are singular.

For every subspace $D\subseteq U'/U$ one has
$\dim\sum_a R_aD\ge\dim D$. Indeed, if $\widetilde D$ is its
preimage in $U'$, the pair
$(\widetilde D,Z+\widetilde D V)$ is feasible for $(L_j,L_{s+1})$,
so its objective is at least $h$. If equality holds for a nonzero
proper $D$, split the family into two square diagonal blocks by
using $D$ and $\sum_a R_aD$ as the first coordinate spaces.
Both diagonal families have the same dimension inequality, by
restriction and passage to preimages. At least one remains singular
after the substitution in \eqref{eq:twopencils}. Repeating gives a
square family $(D_a)$ of order $b\le n^2$ with singular substitution,
full total image, and
\begin{equation}\label{eq:strict}
     \dim\sum_a D_a W>\dim W
                 \qquad (0\ne W\subsetneq K^b).
\end{equation}
In particular $\rk D_1\le\rk R_1$. These properties persist over
$\Omega$. A violation of \eqref{eq:strict} would give two subspaces
of equal intermediate dimension with all images of the first in the
second. Choosing basis matrices with one fixed identity minor for
each gives polynomial equations over $K$ for their entries and the
image coordinates. A solution over $\Omega$ gives one over $K$
by algebraic closedness. The family $(A_a^{\mathsf T})$ also has
\eqref{eq:strict} and full total image since it contains $I$ and
generates $\Mat$.

Take nonzero kernel vectors of the first matrix in
\eqref{eq:twopencils} and of the singular substitution for $(D_a)$.
Write their blocks as $u_i,v_i$ and put
\[
  W=\Span_\Omega\{(u_i,v_i):1\le i\le q\},\qquad
  W'=\sum_a(A_a^{\mathsf T}\oplus D_a)W,\qquad
  d=\dim W,\quad d'=\dim W'.
\]
Then $d'\ge d$, by projecting to the first summand and intersecting
with the second. Indeed both the projected subspace and the
intersection have images of at least their own dimensions.
The two vectors together require at most $d(n+b)+d(q-d)$ parameters.
With them fixed the kernel equations impose $qd'$ independent
linear conditions, one set per block row, on the entries of the
$(Z_a^\circ)^{\mathsf T}$. Here the entries are treated as
unknowns over the field generated by the two vectors. Any further
algebraic relations can only lower the transcendence degree. Hence
\[
          N-1\le d(n+b)+d(q-d)+N-qd'.
\]
Taking $q>(n+n^2)^2+1$ forces $d'=d$. If $d=n+b$, normalize one
nonzero coordinate in each kernel vector to one. The two scalar
rescalings preserve $d,d'$ by the corresponding block diagonal
isomorphism. Then the bound on
the number of parameters improves to $(n+b)q-2$, giving the
impossible inequality $N-1\le N-2$.

Thus $W$ is proper. Equality in the projection and intersection
estimates, in both orders, shows that both projections are full by
\eqref{eq:strict}, since both are nonzero. Both intersections are
zero, since a full intersection would give the entire direct sum.
It follows that $n=b$ and $W$ is the graph of an isomorphism.
The projections of $W'$ are full as well, and $\dim W'=n$.
Thus $W'$ is also the graph of an isomorphism. The inclusion
$(I\oplus D_1)W\subseteq W'$ shows that $D_1$ is invertible.
We conclude that $\rk R_1\ge n$.
\end{proof}

\begin{corollary}\label{cor:chain}
Suppose that in \eqref{eq:repetition} all the simple factors in the
quotient construction have order bounded independently of the prime
$q$, for every transition $m\le j<c$. Then
\[
                         X_s\ge n(c-m)+X_m.
\]
\end{corollary}
\begin{proof}
Take $q$ above the bounds for the finitely many transitions.
Proposition~\ref{prop:transition} gives
$\dim U_{j+1}\ge n+\dim(U_{j+1}\cap Z_j)$.
The intersection contains $U_j$, since $I\in V$.
For the first transition it also contains $L_m$. In fact
$L_mV=L_{m+1}\subseteq Z_{m+1}$, so adjoining $L_m$ to
$U_{m+1}$ preserves feasibility and minimality forces containment.
Summing and using $U_c\subseteq L_s$ proves the bound.
\end{proof}

\section{Continuation along a cyclic orbit}\label{sec:continuation}

We now obtain a family of lower bounds on the increase of $X_j$ over
an interval, with a separate term for its last increment.  There are
two lengths in the argument.  A matrix of polynomials of degree at most
$p$ acts on the right of rows of words, and these rows are extended on
the left by up to $t$ letters.  Taking a matrix of
polynomials allows $t$ to exceed $p$.

Throughout, $K$ is infinite.  Let $\Lambda$ be the finite alphabet indexing $A=(A_a)_{a\in\Lambda}$.
Write $\mathcal P=K\langle x_a:a\in\Lambda\rangle$ for the free
associative algebra with identity and $\mathcal P_j$ for its subspace
of polynomials of degree at most $j$.  Thus $\mathcal P_j(A)=L_j$.
For this section the following properties of the cyclic orbit suffice.
Over an extension $E$ of $K$ let $H$ have dimension $hq$, where
$q\ge 1$.  Let $T$ be an invertible semilinear map on $H$ such that
every $T$-stable subspace has dimension divisible by $q$.  Suppose
$\Phi_a\in\End_E(H)$ commute with $T$, and $C\subseteq H$ is a
$T$-stable subspace.  For $U\subseteq H$ put
\[
   \mathcal W_j U=\sum_{|w|\le j}w(\Phi)U,\qquad
   H_j=\mathcal W_j C .
\]
Assume that $m$ is the first index with $H_m=H$ and that
\begin{equation}\label{cont:seed}
   f\in\mathcal P_c,\quad f(A)=0
   \quad\Longrightarrow\quad f(\Phi)C=0 .
\end{equation}
Let $B$ be a tuple over an extension $\Omega$ of $K$, indexed by
$\Lambda$, generating $M_b(\Omega)$ as a unital $\Omega$-algebra.
The condition on $B$ is
\begin{equation}\label{cont:quotient}
   f\in\mathcal P,\quad f(\Phi)=0
   \quad\Longrightarrow\quad f(B)=0 .
\end{equation}
In both implications the coefficients of $f$ belong to $K$.

\begin{proposition}\label{prop:continuation}
Suppose that $h=m+1+e$ with $e\ge 0$, and that
\[
  l\ge\max\{1,m\},\qquad l+h-1\le c,\qquad l+2h-1\le\ell .
\]
Assume further that
\[
  \rho(m,j)\ge\min\{h,\ell-j\}\qquad(0\le j<\ell).
\]
There exists a bound $D_0$, depending only on $|\Lambda|$ and $l$,
such that if $b>D_0$, then for all integers $p,t$ with
$e<p\le t$ and $p+t<h$ one has
\begin{equation}\label{cont:cost}
  hp+t(l+1)
     \le X_{l+p}-X_l+t\bigl(X_{l+p}-X_{l+p-1}\bigr).
\end{equation}
\end{proposition}

\subsection{Two simultaneous rank conditions}

Fix $p,t$ as in the proposition and set
\[
  r_p=h-1-p,\quad r_t=h-1-t,\quad R=H_{r_p},\quad P=H_{r_t} .
\]
In particular $t\le r_p<m$ and $p\le r_t<m$.  We shall use the identities
\begin{equation}\label{cont:degrees}
   l+t+r_t=l+p+r_p=l+h-1\le c .
\end{equation}

\begin{lemma}\label{cont:joint}
For every sufficiently large $N$ there is a matrix
$Q\in M_N(\mathcal P_p)$ with evaluations $G=Q(A)$ and $J=Q(\Phi)$
such that
\begin{align}
   P^N+J R^N &=H^N, \label{cont:cover}\\
   \dim_K\mathcal D &\le N(X_{l+p}-hp),\label{cont:kernel}
\end{align}
where $\mathcal D=\{y\in L_{l+t}^N:yG\in L_{l+p}^N\}$.
Here superscript $N$ denotes a direct sum, written as columns in
\eqref{cont:cover} and rows in \eqref{cont:kernel}.
\end{lemma}

\begin{proof}
First consider the $E$-space of maps from $R$ to $H/P$ spanned
by the restrictions of $w(\Phi)$ modulo $P$ for $|w|\le p$.
By Theorem~\ref{thm:block}, a surjective matrix of these maps exists
at every sufficiently large size provided that for each $U\subseteq R$
\begin{equation}\label{cont:cut}
  \dim_E(P+\mathcal W_p U)-\dim_E U
                 \ \ge\ \dim_E H-\dim_E R .
\end{equation}
Indeed, the span of the images of $U$ in the quotient is
$(P+\mathcal W_p U)/P$.

It suffices to test \eqref{cont:cut} on $T$-stable $U$.  To see this,
minimize the left side over subspaces of $R$ and take a minimizer
of largest dimension.  The function being minimized is submodular,
since $U\mapsto P+\mathcal W_p U$ preserves sums and maps an
intersection into the intersection of the images.  Hence the sum
of two minimizers is a minimizer.  All the $H_j$ are $T$-stable,
and $T$ is a semilinear isomorphism commuting with the letters.
Thus $TU$ has the same value as $U$.  Maximality of the dimension
gives $TU=U$.

The spaces $H_j$ strictly increase up to $H_m$, since an equality
at consecutive indices would give a subspace invariant under all
letters.  As $C\ne 0$, divisibility of dimensions gives
$\dim_E H_j\ge(j+1)q$ for $j\le m$.  In particular
\[
    \dim_E H-\dim_E R\le (h-r_p-1)q=pq .
\]
If $P+\mathcal W_p U=H$, inequality \eqref{cont:cut} follows from
$U\subseteq R$.  Otherwise, for $T$-stable $U$ consider the spaces
$\mathcal W_j(C+U)$.  They eventually fill $H$, and the space at
$j=p$ is contained in $P+\mathcal W_p U$ since $p\le r_t$.  Hence
each of the first $p$ inclusions is strict, and each increases the
dimension by at least $q$.  This proves \eqref{cont:cut} and gives
\eqref{cont:cover} with polynomial coefficients initially in $E$.

For the row condition consider the maps
\[
   L_{l+t}\longrightarrow M_n(K)/L_{l+p},\qquad
   y\longmapsto yz+L_{l+p}\qquad (z\in L_p).
\]
Given $U\subseteq L_{l+t}$, set $Y_j=U L_j+L_{l+j}$
for $0\le j\le p$.  Then $Y_j\subseteq L_{l+t+j}$,
and $Y_{j+1}=Y_jV+L_{l+j+1}$.  For $j<p$ we have
\begin{align*}
 \dim_K Y_{j+1}-\dim_K Y_j
    &\ge \rho(l+j+1,l+t+j)\\
    &\ge \rho(m,l+t+j)\ge h .
\end{align*}
Here $m\le l$ and $l+t+p+h\le l+2h-1\le\ell$.
Summing gives
\[
   \dim_K(U L_p+L_{l+p})-\dim_K U\ge hp .
\]
For the maps into the quotient this says that the dimension of $U$
minus the dimension of the span of its images is at most $X_{l+p}-hp$.
Theorem~\ref{thm:block} therefore gives \eqref{cont:kernel} for
some matrix $G$ with entries in $L_p$ at every sufficiently large
size.  Every such entry has a representative in $\mathcal P_p$.

Finally, regard the coefficients of all the entries of $Q$ as
independent variables.  The two rank conditions are each witnessed
by a nonzero minor polynomial, one over $E$ and one over $K$.
Their product is nonzero over $E$.  Since $K$ is infinite, it is
nonzero at some point with all coordinates in $K$.  This gives
both conditions for the same $Q$.
\end{proof}

\subsection{Transfer of polynomial rows}

Fix $N>0$ and $Q$ as in Lemma~\ref{cont:joint}.  A row
$Y\in\mathcal P_{l+t}^N$ will be called admissible if there is a row
$Z\in\mathcal P_{l+p}^N$ satisfying
\begin{equation}\label{cont:admissible}
    Y(A)G=Z(A),\qquad
    Y(\Phi)J\big|_{R^N}=Z(\Phi)\big|_{R^N}.
\end{equation}
A row of endomorphisms acts by summing its values on a column.
The admissible rows form a $K$-subspace $\mathcal A$, with
$\mathcal P_l^N\subseteq\mathcal A$ by taking $Z=YQ$.
Also $Y(A)\in\mathcal D$ for every $Y\in\mathcal A$, so
$L_l^N\subseteq\mathcal D$.

\begin{lemma}\label{cont:rows}
For $Y\in\mathcal A$ the following implications hold.
\begin{enumerate}
\item If $Y(A)=0$, then $Y(B)=0$.
\item If $\deg Y\le l+t-1$ and $Y(A)G\in L_{l+p-1}^N$, then
      $x_aY\in\mathcal A$ for every $a\in\Lambda$.
\end{enumerate}
\end{lemma}

\begin{proof}
For any $f\in\mathcal P_i$ with $f(A)=0$ and $i+j\le c$,
\begin{equation}\label{cont:transfer}
     f(\Phi)H_j=0 .
\end{equation}
Indeed, apply \eqref{cont:seed} to $fw$ for all words $w$ of
length at most $j$.  If $Y(A)=0$, then also $Z(A)=0$ in
\eqref{cont:admissible}.  By \eqref{cont:degrees} and
\eqref{cont:transfer}, $Y(\Phi)$ vanishes on $P^N$ and $Z(\Phi)$
vanishes on $R^N$.  Thus $Y(\Phi)$ vanishes on $P^N+JR^N=H^N$.
Each entry vanishes separately on $H$, so \eqref{cont:quotient}
proves the first assertion.

For the second assertion choose $Z'\in\mathcal P_{l+p-1}^N$
with $Z'(A)=Y(A)G$.  The row $Z-Z'$ vanishes at $A$ and has
degree at most $l+p$.  By \eqref{cont:transfer}, its evaluation at
$\Phi$ vanishes on $R^N$.  Thus $Z'$ may replace $Z$ in
\eqref{cont:admissible}.  Multiplying both equalities on the left by
the corresponding letter gives \eqref{cont:admissible} for $x_aY$
with representative $x_aZ'$.
\end{proof}

The second implication uses the same quotient
$L_{l+p}/L_{l+p-1}$ at every step.  This will allow us to count
all failures of extension in a single space, even when they occur
at different word lengths.

\subsection{Normal suffixes and leading terms}

Order the alphabet and use the length-lexicographic order on words.
Let $\mathcal N$ be the set of normal words of $B$ over $\Omega$.
For $1\le t\le l$ put
\[
   \Sigma_t=\{w:|w|=l,\ \text{there exists }v
                    \text{ with } |v|=t,\ vw\in\mathcal N\}.
\]
Write $a_l=\sum_{j=0}^l|\Lambda|^j$.  We claim that
\begin{equation}\label{cont:suffix}
    b>D_0:=2l a_l^3+1\quad\Longrightarrow\quad
    |\Sigma_t|\ge l+1\qquad (1\le t\le l).
\end{equation}
To see this, delete the first $t$ letters from every word in
$\mathcal N$, retaining the empty word when the length is at most
$t$.  The resulting set $\mathcal N'$ is closed under taking
contiguous factors.  Indeed, any nonempty factor still has at least
$t$ letters to its left in the original normal word, and adjoining
the $t$ immediately preceding letters gives another normal word.
Also $\mathcal N'\subseteq\mathcal N$, and its words of length $l$
are precisely $\Sigma_t$.  No nonempty word has its $b$-th power in
$\mathcal N'$.  If $|\Sigma_t|\le l$, Lemma~\ref{lem:language} gives
\[
   b^2=|\mathcal N|\le a_l|\mathcal N'|
               \le (b+2)l a_l^3 .
\]
The first inequality counts the discarded prefixes.  The displayed
bound is impossible for $b>D_0$, proving \eqref{cont:suffix}.

\begin{proof}[Proof of Proposition~\ref{prop:continuation}]
The inequality $t\le r_p<m\le l$ allows us to apply
\eqref{cont:suffix}.  Order the monomials in a polynomial row by
their word first and then by their coordinate in $\{1,\ldots,N\}$.
Call $(w,i)$ a leading pair if it is the largest monomial of a
nonzero row of $\mathcal A$.  The ordering is preserved by prefixing
every word by the same letter.  Also, the length of a leading word
is the degree of its row.

There are $N|\Sigma_t|$ initial pairs $(w,i)$ with $w\in\Sigma_t$,
all of them leading pairs since $\mathcal P_l^N\subseteq\mathcal A$.
Call one of them blocked if for some word $v$ of length less than
$t$ and some letter $a$, the pair $(vw,i)$ is leading but
$(avw,i)$ is not.  Denote the number of blocked pairs by $\beta$.

For each blocked pair choose such $v,a$ and a row $Y$ with
leading pair $(vw,i)$.  The chosen leading pairs are distinct,
as the coordinate and the last $l$ letters recover the initial
pair.  We claim the corresponding products $Y(A)G$ are linearly
independent modulo $L_{l+p-1}^N$.  Otherwise take a nontrivial
combination whose product is in $L_{l+p-1}^N$.  The resulting row
has degree at most $l+t-1$, and its leading pair is the largest
one appearing with nonzero coefficient.  By Lemma~\ref{cont:rows}
it can be prefixed by its missing letter, contradicting the choice
of that pair.  All products lie in $L_{l+p}^N$, so
\begin{equation}\label{cont:blocked}
     \beta\le N(X_{l+p}-X_{l+p-1}).
\end{equation}

For each unblocked pair $(w,i)$, every $(vw,i)$ with $|v|\le t$
is leading, by induction on $|v|$.  Choose a word $v$ of length
$t$ with $vw$ normal for $B$.  For $1\le j\le t$, take the suffix
$v_j$ of $v$ of length $j$ and select an admissible row with
leading pair $(v_jw,i)$.  These leading words are normal since
they are factors of $vw$.  All selected pairs are distinct, by
their lengths, coordinates and last $l$ letters.

The evaluations at $A$ of these rows are independent modulo $L_l^N$.
Indeed, if a nontrivial combination $Y$ satisfies $Y(A)\in L_l^N$,
choose $Y_0\in\mathcal P_l^N$ with $Y_0(A)=Y(A)$.
Lemma~\ref{cont:rows} applied to $Y-Y_0$ gives $Y(B)=Y_0(B)$.
But in the leading coordinate of $Y$ this equality expresses a
normal word of length greater than $l$ as a linear combination of
earlier words, a contradiction.  Since all evaluations at $A$ lie
in $\mathcal D$, \eqref{cont:kernel} yields
\[
 t\bigl(N|\Sigma_t|-\beta\bigr)
    \le \dim_K\mathcal D-NX_l
    \le N(X_{l+p}-hp-X_l).
\]
Insert \eqref{cont:suffix} and \eqref{cont:blocked} and divide by
$N$ to obtain \eqref{cont:cost}.
\end{proof}

\section{Dimension estimates and the linear coefficient}\label{sec:area}

\begin{proposition}\label{prop:preliminary}
Let $V$ be a generating subspace of $M_n(K)$ containing the identity,
with $K$ algebraically closed and $n\ge2$. If $\ell$ is the least index
such that $V^\ell=M_n(K)$, then $2(\ell-1)^2<9n^2$.
\end{proposition}

We argue by contradiction. Throughout this section put $M=\ell-1$
and assume
\begin{equation}\label{eq:large}
                9n^2\le 2M^2,\qquad\text{so that}\qquad
                M\ge \tfrac{21}{10}n .
\end{equation}
We first locate the repeated values needed in Section~\ref{sec:action}.
We then use Proposition~\ref{prop:continuation} to rule out large
simple factors.

\subsection{Choosing an increment}
Let $g$ be the first positive index with $w_g\le g$. Such an index
exists since the spaces stabilize. For $j<g$ we have
\begin{equation}\label{eq:triangle}
                   X_j\ge (j+1)(j+2)/2 .
\end{equation}
Choose $u$ minimal among the values $w_k$ with $k\ge1$,
$w_k\le k$ and $k+w_k<M$, and fix a realizing $k$.

To justify this choice, put $a=\lceil 74n/100\rceil$. We have
$2a\le M$ and $a(M-a)>n^2$, since $a\le n$ and
$0.74(2.1-0.74)>1$. If there were no eligible increment below $a$,
we would have $g\ge a$ and
$w_j\ge\min(a,M-j)$ for $a\le j\le M$. Otherwise the smaller
increment would itself be eligible. Summing from $a$ to $M$ and
using \eqref{eq:triangle} at $a-1$ would give $X_M\ge a(M-a)>n^2$.
Thus $u$ exists and
\[
       1\le u\le g\le k,\qquad k+u<M,\qquad u<0.74n .
\]
Here $g<u$ would make $w_g$ a smaller eligible increment.
Minimality also gives
\begin{equation}\label{eq:lowerw}
                 w_j\ge\min(u,M-j)\qquad(u\le j\le M).
\end{equation}
Summing from $g$ to $M$ yields
\begin{equation}\label{eq:profile}
       g^2+2(M-g)u\le 2n^2+u^2.
\end{equation}
Indeed the sum including $X_{g-1}$ is at least
$g(g+1)/2+(M-u-g+1)u+u(u-1)/2$. Subtracting $(g-u)^2$
in \eqref{eq:profile} gives $u(M-u)\le n^2\le 2M^2/9$.
Since $2u<M$, this implies
\begin{equation}\label{eq:third}
                              3u\le M .
\end{equation}

\subsection{Choosing the two repetitions}
The entries $\rho(0,k),\ldots,\rho(k,k)$ increase weakly from $1$
to at most $w_k=u\le k$ by \eqref{eq:cutjump}. Let $i$ be the
last index with $i<k$ and $\rho(i,k)=\rho(i+1,k)$. The remaining
$k-i-1$ steps are strict, so
\[
                         \rho(i,k)+k-i-1\le u.
\]
The sequence $\rho(i,j)$ for $k\le j\le M$ is positive and
nonincreasing. Since $k+u<M$, it too has a repeated value. Choose
the last $s$ with $k\le s<M$ and $\rho(i,s)=\rho(i,s+1)=h$.
Then $\rho(i,j)\ge\ell-j$ for $s<j\le M$, by counting the strict
decreases after $s+1$. In particular $s+h\ge M$.

Take $c,m$ as in \eqref{eq:repetition}. Combining the preceding
inequalities with \eqref{eq:rectangle} yields
\begin{equation}\label{eq:chosen}
 \begin{gathered}
   m<h\le u,\qquad k+h\le i+1+u,\qquad
   c=i+s-k+1\ge s+h-u\ge M-u,\\
   \rho(m,j)\ge\min(h,\ell-j)\qquad(0\le j<\ell).
 \end{gathered}
\end{equation}
For the last assertion, use monotonicity up to column $s$, and
persistence of the equality of rows $m,i$ thereafter.

\subsection{Bounding the simple factors}
Consider any of the quotient actions in Section~\ref{sec:action}
and any absolute simple factor $B$ of order $b$. It satisfies
\eqref{cont:quotient}, and the action satisfies \eqref{cont:seed}.
We show that $b$ is bounded independently of $q$.

If $m+g\le c$, every relation of degree at most $g$ at $A$ holds
at $\Phi$, by applying it to $H_m$ as in \eqref{cont:transfer}.
Hence it holds at $B$. In particular a word of length $g$ that is
normal for $B$ is normal for $A$, since a reduction at $A$ uses
only earlier words and coefficients in $K$. Thus $B$ has at most
$w_g\le g$ normal words of length $g$. Lemma~\ref{lem:language}
bounds $b^2$ by a constant times $b+2$, as desired.

Suppose now that $c<m+g$. Put
\[
            l=M-u-h,\qquad e=h-m-1 .
\]
Equations \eqref{eq:third} and \eqref{eq:chosen} give
$l\ge u\ge h>m$, $l+h\le c$, $l+e<g$ and $l+2h\le M$.
We also have $h\ge4$. Otherwise
\[
                1\le M-u-g\le c-g<m<h\le3 .
\]
Then $M-u-g=1$, $u\ge h=3$, and $M\ge7$. Substituting
$u=M-g-1$ into \eqref{eq:profile} gives
\[
      M^2/2\le g^2+(M-g)^2\le 2n^2+1\le 4M^2/9+1 ,
\]
which is impossible for $M\ge7$.

If $b>D_0$ as in Proposition~\ref{prop:continuation}, all the
inequalities \eqref{cont:cost} hold. Set
\[
  r=\left\lfloor\frac{h-1}{2}\right\rfloor,\qquad
  J=l+1-h,\qquad Y_p=X_{l+p}-X_l-hp\quad(0\le p\le r).
\]
For $1\le p\le r$ take $t=h-1-p$, so $t\ge p$. If $p>e$, using
$w_{l+p}=h+Y_p-Y_{p-1}$ in \eqref{cont:cost} gives
\begin{equation}\label{eq:step}
                    (t+1)Y_p\ge t(Y_{p-1}+J).
\end{equation}
If $p\le e$, then $l+p<g$, hence $w_{l+p}\ge l+p+1$.
In this range $Y_p\ge Y_{p-1}+J$ and $Y_0=0$, so
\eqref{eq:step} still holds.

The dependence of $t$ on $p$ makes \eqref{eq:step} telescope.
Dividing by $t(t+1)$ and summing through $p$ gives
\[
           \frac{Y_p}{t}\ \ge\ J\sum_{a=h-p}^{h-1}\frac1a
                    \ \ge\ \frac{2pJ}{h+t}.
\]
The second inequality follows by comparing the harmonic and
arithmetic means. At $p=r$, either $t=r$ or $t=r+1$, so
$6rt\ge(h-2)(h+t)$ and
\begin{equation}\label{eq:midpoint}
                         3Y_r\ge(h-2)J.
\end{equation}

We now keep the actual increments from $l+1$ to $l+r$ in the
dimension count. Since $l<g$ and $l+r\le M-u$, \eqref{eq:triangle}
and \eqref{eq:lowerw} imply
\[
 n^2\ge X_M\ge
 \frac{(l+1)(l+2)}2+hr+Y_r+(M-u-l-r)u+\frac{u(u-1)}2 .
\]
Using $l\ge u$ and $M=l+u+h$, we deduce
\[
       2n^2\ge l^2+2u(u+h)-u^2+2(h-u)r+2Y_r .
\]
The coefficient of $r$ is nonpositive. Use $2r\le h-1$,
\eqref{eq:midpoint}, and set $x=M-3u\ge0$, $z=u-h\ge0$.
Substitution of $J=x+1+2z$ gives
\begin{align*}
 0\ \ge\ 2n^2-\tfrac49 M^2
    &\ge \tfrac59 x^2-\tfrac43 x+\tfrac43 xz+z^2
                   +\tfrac{h-5}{3}z+\tfrac{2(h-2)}3\\
    &\ge -\tfrac45-\tfrac1{36}+\tfrac43>0 .
\end{align*}
The last line follows by completing the squares in $x$ and $z$
and using $h\ge4$. This contradiction proves $b\le D_0$ in the
case $c<m+g$.

\begin{proof}[Conclusion of the proof of Proposition~\ref{prop:preliminary}]
By Corollary~\ref{cor:chain}, \eqref{eq:chosen} and $m<h\le g$,
\begin{align*}
 X_s &\ge n(c-m)+X_m\\
     &\ge n(s-u+1)+n(h-m-1)+(m+1)(m+2)/2\\
     &\ge n(s-u+1)+h(h+1)/2 .
\end{align*}
Indeed, each of $m+2,\ldots,h$ is at most $n$. Put $v=M-s\le h$.
The last $v$ increments contribute at least $v(v-1)/2$ by
\eqref{eq:lowerw}. Since $h(h+1)+v(v-1)\ge 2v^2$, it follows that
\[
       n(M-u)\le n^2+v(n-v)\le\tfrac54 n^2 .
\]
But $M\ge 2.1n$ and $u<0.74n$ give $M-u>1.36n$.
This contradiction proves \eqref{eq:preliminary}.
\end{proof}

\section{Minimal polynomials in the first word space}\label{sec:degree}

We work over an algebraically closed field \(K\). Let \(E=K^n\),
let \(V\subseteq M_n(K)\) be a generating subspace containing \(I\),
and put \(L_j=V^j\), with \(L_0=KI\). Write \(\mu_A\) for the minimal
polynomial of \(A\).

\begin{proposition}\label{prop:degree}
If \(L_{2n-2}\ne M_n(K)\), then
\[
  3\le D\le \frac n2,
  \qquad D=\max_{A\in V}\deg\mu_A .
\]
\end{proposition}

The main point is the upper bound. For fixed \(A\in V\) we construct a
monic annihilating polynomial by successively choosing factors \(x-c\).
Each factor will decrease the rank of the current product by at least
two. To find such a factor, we must relate the rank on the whole of
\(E\) to the rank on the image of a possibly singular matrix representing
a trace functional.

\subsection{A trace functional and vector orbits}

Assume throughout this section that \(L_{2n-2}\ne M_n(K)\), so \(n\ge2\).
By nondegeneracy of the trace pairing, there is a nonzero \(T\in M_n(K)\)
such that
\[
  \tr(XT)=0\qquad (X\in L_{2n-2}).
\]
For any nonzero subspace \(U\subseteq E\), the spaces \(L_jU\) grow
strictly until they equal \(E\). Indeed, equality at any step makes
the space invariant under \(V\), hence under \(M_n(K)\). In particular
\(L_{n-1}u=E\) for every nonzero \(u\in E\).

\begin{lemma}\label{deg:rank}
For every \(X\in L_n\), either \(XT=0\) or \(\rk(XT)\ge2\).
\end{lemma}

\begin{proof}
First take \(X\in L_{n-1}\). If \(XT=u\varphi\) with \(u\ne0\)
and \(0\ne\varphi\in E^*\), then
\[
  \varphi(Yu)=\tr(YXT)=0\qquad(Y\in L_{n-1}),
\]
contrary to \(L_{n-1}u=E\).

We claim that in fact \(L_{n-2}u=E\) for every \(u\ne0\).
If this fails for some \(u\ne0\), then \(F_i=L_i u\) for
\(0\le i\le n-1\) form a complete flag with \(\dim F_i=i+1\),
by strict growth. For each \(i<n-1\) the
elements of \(V\) preserving \(F_i\) form a proper linear subspace.
Since \(K\) is infinite, we can choose \(B\in V\) outside their union.
Then \(F_{i+1}=F_i+BF_i\), and hence \(u,Bu,\ldots,B^{n-1}u\)
span \(E\). For each \(c\in K\) it follows that
\(E=Ku+(B-cI)E\), so \(\dim\ker(B-cI)\le1\).

Choose a monic polynomial \(q\) of least degree with \(q(B)T=0\).
Its degree is between \(1\) and \(n\), since the characteristic
polynomial of \(B\) annihilates \(B\). Write \(q=(x-c)p\) over \(K\).
Then \(p(B)T\ne0\) has image in \(\ker(B-cI)\), giving a rank-one
product with \(p(B)\in L_{n-1}\). This contradicts the first paragraph
and proves the claim. Now for \(X\in L_n\) the same trace calculation
applies with \(Y\in L_{n-2}\), proving the lemma.
\end{proof}

Set
\[
  U_i=L_i\im T,\qquad g_i=\dim U_i .
\]
In particular \(g_0\ge2\) by Lemma~\ref{deg:rank}. Suppose that
\(P\in L_e\) and \(a\) is the least index such that \(PU_a\ne0\).
Choose a word \(w\) of length \(a\) in \(V\) with \(PwT\ne0\).
For each \(0\le j<a\), write \(w=yz\) with \(z\) of length \(j+1\).
Then \(zT\) maps into \(U_{j+1}\), and \(Py\) vanishes on \(U_j\) by
minimality of \(a\). Thus \(PwT\) factors through \(U_{j+1}/U_j\).
Hence \(g_{j+1}-g_j\ge\rk(PwT)\) for \(0\le j<a\). If \(e+a\le n\),
then \(\rk(PwT)\ge2\) by Lemma~\ref{deg:rank}, and summation gives
\begin{equation}\label{deg:growth}
  g_j\ge 2+2j\qquad(0\le j\le a).
\end{equation}

\subsection{Kernels of products of shifts}

Fix \(A\in V\). We count the factors in a product of shifts \(A-cI\)
with multiplicity. A subproduct is obtained by deleting any selection
of factors, and the empty product is \(I\). All such factors commute.

\begin{lemma}\label{deg:kernel}
Let \(P\) be a product of \(d\) shifts that annihilates \(U_i\), and
suppose no proper subproduct annihilates \(U_i\). If
\[
  i\le b,\qquad d\le b+1,\qquad i+d\le n+1,
\]
then \(\dim(U_b\cap\ker P)\ge2d\).
\end{lemma}

\begin{proof}
We induct on \(i\). For \(i=0\) put \(Q=I\). For \(i>0\) choose a
shortest subproduct \(Q\) of \(P\) annihilating \(U_{i-1}\).
Let \(e\) be its number of factors and \(h=d-e\). In either case,
using the induction hypothesis for \(i>0\), we have
\(\dim(U_b\cap\ker Q)\ge2e\).

Starting from \(Q\), multiply by the remaining \(h\) factors in any
order. Each of the last \(\min(h,b+1-i)\) steps increases the dimension
of the kernel inside \(U_b\) by at least two. To verify this, write
\(P=CHM\), where \(M\) is the current product, \(H\) is the next
shift and \(C\) has at most \(b-i\) factors. By minimality of \(P\)
there is an \(X\in L_i\) with \(CMXT\ne0\). Since \(d-1+i\le n\),
Lemma~\ref{deg:rank} gives \(\rk(CMXT)\ge2\). Now
\[
  \im(CXT)\subseteq U_b\cap\ker(HM),\qquad
  \rk(MCXT)=\rk(CMXT)\ge2 .
\]
Indeed, \(HMCXT=PXT=0\). Restricting \(M\) to \(U_b\cap\ker(HM)\)
gives the asserted increase.

If \(h\le b+1-i\), the resulting dimension is at least \(2e+2h=2d\).
Otherwise \(i>0\), and \(Q\) is a proper subproduct of \(P\). Hence
\(QU_{i-1}=0\) but \(QU_i\ne0\). Since \(e+i\le n\),
\eqref{deg:growth} applied to \(Q\) gives \(g_{i-1}\ge2i\).
As \(U_{i-1}\subseteq U_b\cap\ker Q\), the final \(b+1-i\)
steps give dimension at least \(2i+2(b+1-i)\ge2d\).
\end{proof}

\begin{lemma}\label{deg:contact}
Let \(P\ne0\) be a product of \(d\) shifts with \(2d\le n+1\).
For every integer \(k\ge0\) such that
\[
   k\ge d-1,\qquad k+d+\rk P>n,
\]
there exists \(X\in L_k\) with \(PXT\ne0\).
\end{lemma}

\begin{proof}
We induct on \(d\), the assertion for \(d=0\) following from \(T\ne0\).
Let \(d\ge1\) and suppose \(PU_k=0\). Put \(b=d-1\).
Since \(U_k\subseteq\ker P\ne E\), strict growth gives
\[
   g_b\le g_k-(k-b)\le n-\rk P-k+b<2d .
\]
For a proper subproduct \(Q\) with \(e<d\) factors, we have \(Q\ne0\).
Since \(n-e\ge e-1\) and \(\rk Q>0\), the induction hypothesis
with \(k'=n-e\) gives \(QU_{n-e}\ne0\).
If \(QU_b=0\), its first nonzero action occurs at an index \(a\)
with \(b<a\le n-e\). Equation~\eqref{deg:growth} would give
\(g_b\ge2+2b=2d\). Thus no proper subproduct annihilates \(U_b\).
Since \(b+d=2d-1\le n\), Lemma~\ref{deg:kernel} with \(i=b\)
now gives \(g_b\ge2d\), a contradiction.
\end{proof}

\begin{proof}[Proof of Proposition~\ref{prop:degree}]
For the upper bound, start with \(P=I\) and maintain
\[
  2d+r\le n,\qquad r=\rk P,
\]
where \(d\) is the number of shifts in \(P\). If \(r>0\), set
\(k=n+1-d-r\). Then \(k\ge d+1\), and Lemma~\ref{deg:contact}
supplies \(X\in L_k\) with \(PXT\ne0\). The space \(\im P\) is
\(A\)-invariant. Its dimension is \(r\), so the characteristic polynomial
of the restriction of \(A\) to this space annihilates \(PXT\) on the
left. Choose a monic polynomial \(q\) of least degree with
\(q(A)PXT=0\), and write \(q=(x-c)p\). We have \(\deg p\le r-1\), whence
\[
  p(A)PX\in L_{r-1+d+k}=L_n .
\]
By minimality and Lemma~\ref{deg:rank}, \(p(A)PXT\) has rank at least
two. Its image lies in \(\im P\cap\ker(A-cI)\), so
\[
  \rk\bigl((A-cI)P\bigr)\le r-2 .
\]
Replacing \(P\) by \((A-cI)P\) preserves the inequality and strictly
decreases the rank. At termination we have a monic polynomial
annihilating \(A\) of degree at most \(n/2\). This holds for each
\(A\in V\).

For the lower bound, suppose \(D\le2\). Then \(X^2\in V\) for all
\(X\in V\), and expanding \((X+Y)^2\) yields \(XY+YX\in V\).
In a word of length \(m\), adjacent letters may therefore be
interchanged at the cost of a sign modulo \(L_{m-1}\), and any word
with a repeated letter belongs to \(L_{m-1}\). This holds also in
characteristic two.

For \(1\le j\le 2n-2\), choose a word
\(w=X_1\cdots X_{j+1}\notin L_j\). Such a word exists since
\(L_j=L_{j+1}\) would imply \(L_j=M_n(K)\).
The \(j+1\) words obtained by deleting one letter are linearly
independent modulo \(L_{j-1}\). Indeed, left multiplication by \(X_i\)
takes the \(i\)-th deletion to \(\pm w\) modulo \(L_j\), and every other
deletion to zero modulo \(L_j\). Consequently
\[
  \dim L_{2n-2}\ge 1+\sum_{j=1}^{2n-2}(j+1)=n(2n-1)>n^2 ,
\]
a contradiction.
\end{proof}

\section{From asymptotic bounds for pairs to finite bounds}\label{sec:transfer}

Let $K$ be algebraically closed and let $S$ generate $M_n(K)$, where
$n\ge 2$. Write $V=W_1(S)$, $L_j=V^j$, $L_0=KI$, and $\ell=\ell(S)$.
Put
\[
 D=\max_{X\in V}\deg\mu_X,\qquad d=D-1,
\]
where $\mu_X$ is the minimal polynomial of $X$ over $K$. Since $V$
contains a nonscalar matrix, $d\ge 1$.

\begin{proposition}\label{prop:transfer}
Suppose that $\alpha\ge 2$ and that, for each $\varepsilon>0$, every
generating pair of $M_N(K)$ has length at most
$(\alpha+\varepsilon)N$ for all sufficiently large $N$.
Then the following estimates hold.
\begin{enumerate}
\item For every integer $k\ge 0$ with $kD<n$,
\begin{equation}\label{amp:shift}
 \ell\le \alpha(n-k-1).
\end{equation}
\item For every integer $h\ge 0$ with $L_h\ne M_n(K)$,
\begin{equation}\label{amp:weighted}
 h+1+\left\lceil\frac{h+1}{d}\right\rceil\le \alpha n.
\end{equation}
In particular, $\ell+\lceil\ell/d\rceil\le\alpha n$.
\end{enumerate}
\end{proposition}

\noindent\emph{Proof of Proposition~\ref{prop:transfer}.}
The two estimates arise from different choices of a generating pair in
a larger matrix algebra. In the first construction a scalar shift reduces
the order of the pair. In the second, the degree bound limits the number
of letters that a single factor in a compressed product can contribute.

\subsection{Products of moments}

Take linear maps $B\colon K^n\to K^N$ and $C\colon K^N\to K^n$,
and a matrix $P\in M_N(K)$. Set
\[
 Q=BC,\qquad H_j=CP^jB\quad(j\ge 0).
\]
We call the $H_j$ the moments of this representation. If the moments
generate $M_n(K)$ as a unital algebra, the unital algebra $\mathcal A$
generated by $P,Q$ contains $BXC$ for every $X\in M_n(K)$. Indeed,
\[
 B H_{j_1}\cdots H_{j_r} C
   = QP^{j_1}Q\cdots P^{j_r}Q,
\]
and $BIC=Q$ handles the empty product.

Conversely, for a word $w=P^{j_1}Q P^{j_2}Q\cdots QP^{j_r}$ with
$r\ge 1$ and $j_i\ge 0$, we have
\begin{equation}\label{amp:compress}
 CwB=H_{j_1}\cdots H_{j_r},\qquad |w|+1=\sum_{i=1}^r(j_i+1).
\end{equation}
Assume that both the moments and the pair generate their respective
full algebras. Write $\lambda=\ell(\{P,Q\})$. For any proper $L_h$ there
is a word $w$ of length at most $\lambda$ with $CwB\notin L_h$.
Otherwise $CM_N(K)B\subseteq L_h$, since words of length at most
$\lambda$ span $M_N(K)$. By \eqref{amp:compress} this includes every
nonempty product of moments. Together with $I\in L_h$ these products
span $M_n(K)$, a contradiction.

For both constructions fix a basis $A_1,\ldots,A_s$ of $V$ and put
\[
 A(z)=\sum_{i=0}^s A_i z^i,\qquad A_0=I.
\]
We let an integer $m$ tend to infinity with $s$ fixed, and write
$t=m+1-s$.

\subsection{Interpolation after scalar shifts}

Fix $k$ as in \eqref{amp:shift}. Every $X\in V$ admits $u\in K$ with
\begin{equation}\label{amp:rank}
 \rk(X-uI)\le n-k-1.
\end{equation}
Indeed, its minimal polynomial splits into at most $D$ linear factors
counted with multiplicity. The nullity of a product is at most the sum
of the nullities of its factors, by restriction of the left factor to
the image of the right factor. If all shifts had nullity at most $k$,
the zero matrix $\mu_X(X)$ would have nullity at most $kD<n$.

For each $z\in K$ choose such a shift for $A(z)$. Since $K$ is infinite,
some rank $p\le n-k-1$ occurs for infinitely many $z$. We have $p>0$,
since a polynomial matrix that is scalar at infinitely many points has
only scalar coefficients. For $m\ge s$ choose distinct points
$z_0,\ldots,z_m$ of rank $p$ after the chosen shifts $u_0,\ldots,u_m$.
Define
\[
 c_i=\prod_{a\ne i}(z_i-z_a)^{-1},\qquad
 Y_i=c_i\bigl(A(z_i)-u_iI\bigr).
\]
Comparing coefficients of $z^m$ in the interpolation formula for $z^b$
gives $\sum_i c_i z_i^b=0$ for $0\le b<m$. The unital algebra generated by
the $Y_i$ contains the values $A(z_i)$ and hence, by interpolation, all
coefficients of $A(z)$. Thus it equals $M_n(K)$.

Factor $Y_i=C_iB_i$ through $K^p$ with $B_i$ surjective and $C_i$
injective. On $K^N=\bigoplus_{i=0}^m K^p$, where $N=(m+1)p$, take $P$
to act by $z_i I_p$ on the $i$th summand. Let $B$ have block rows $B_i$
and $C$ have block columns $C_i$. Then
\[
 H_j=\sum_{i=0}^m z_i^j Y_i\in V.
\]
The coefficient matrix $(z_i^j)_{0\le j,i\le m}$ is invertible by
interpolation, so the moments generate $M_n(K)$. The pair $P,Q$ also
generates. Indeed, the projections onto the summands are polynomials
in $P$. Applying them on either side of $BXC\in\mathcal A$ isolates
the $(i,a)$ block $B_iXC_a$. As $X$ varies this block ranges over
$M_p(K)$, by the surjectivity of $B_i$ and the injectivity of $C_a$.

If $j+1<t$, then $j+s<m$. The sums $\sum_i c_i z_i^{j+b}$ vanish
for $0\le b\le s$, so $H_j$ is scalar. Choose $w$ as in
\eqref{amp:compress} with $CwB\notin L_{\ell-1}$ and $|w|\le\lambda$.
Its product of moments must contain at least $\ell$ nonscalar factors,
each with $j_i+1\ge t$. Consequently
\[
 (m+1-s)\ell\le \lambda+1\le(\alpha+\varepsilon)(m+1)p+1
\]
for every fixed $\varepsilon>0$ and all sufficiently large $m$.
Dividing by $m+1$ and letting first $m\to\infty$ and then
$\varepsilon\downarrow0$ gives $\ell\le\alpha p$, proving
\eqref{amp:shift}.

\subsection{A block companion matrix}

For the weighted estimate take $m\ge 2s$ and $N=(m+1)n$. Denote the
coordinate inclusions and projections of the $m+1$ copies of $K^n$
by $E_i$ and $F_i$, respectively, with indices from $0$ to $m$.
Set $A_i=0$ for $i>s$. Define $P$ by
\[
 PE_i=E_{i+1}+E_0 A_{m-i}\quad(0\le i\le m),\qquad E_{m+1}=0,
 \qquad B=E_0,\quad C=F_m.
\]
The generating series of the moments is
\begin{equation}\label{amp:series}
 \sum_{j\ge 0}H_j z^j
 =F_m(I-zP)^{-1}E_0
 =z^m\bigl(I-R(z)\bigr)^{-1},
 \qquad R(z)=\sum_{i=0}^s A_i z^{m+1-i}.
\end{equation}
Indeed, the block rows $Z_i$ of $(I-zP)^{-1}E_0$ satisfy
$Z_i=z^iZ_0$ and $Z_0=I+R(z)Z_0$. This argument takes place in
formal power series.

Every term of $R$ has degree at least $t$, and $2t>m+1$. Thus in
the expansion $I+R+R^2+\cdots$ only $R$ contributes to degrees
$m+1-i$ for $0\le i\le s$. In particular $H_{2m+1-i}=A_i$, so the
moments generate $M_n(K)$. It follows that $E_0XF_m\in\mathcal A$
for all $X$. Successive left multiplications by $P$ and subtraction
of the terms $E_0 A_{m-i}XF_m$ give every $E_iXF_m$.
Since $F_mP^{m-a}=F_a$ for $0\le a\le m$, the algebra contains
every $E_iXF_a$, proving generation by the pair.

There are two bounds on the length needed for an individual moment.
First, $H_j=0$ for $j<m$, and for $j\ge m$ the expansion of
\eqref{amp:series} gives
\[
 H_j\in L_{\lfloor(j-m)/t\rfloor}.
\]
Indeed, each coefficient of $R^b$ belongs to $L_b$ and $R^b$ has
no terms of degree less than $bt$. Second, all $H_j$ lie in $L_d$.
To see this, evaluate the rational matrix on the right of
\eqref{amp:series} at any $x\in K$ such that $I-R(x)$ is
invertible. This excludes only finitely many points since the determinant
at zero is one. The matrix $I-R(x)$ belongs to $V$, so its inverse
is a polynomial in it of degree at most $D-1$, by its minimal
polynomial. Hence $x^m(I-R(x))^{-1}\in L_d$. Applying any linear
functional annihilating $L_d$ to the right side of \eqref{amp:series}
now gives a rational function vanishing at infinitely many points.
It is identically zero, and its coefficients at zero vanish as well.
This proves the second bound.

For each nonzero $H_j$, taking
$b=\min\{d,\lfloor(j-m)/t\rfloor\}$ therefore gives
\[
 H_j\in L_b,\qquad b\le d,\qquad t(b+1)\le j+1.
\]
Fix $h$ with $L_h$ proper and take $w$ as in \eqref{amp:compress}
with $|w|\le\lambda$ and $CwB\notin L_h$. Each factor in this product
is nonzero. If $b_i$ are the corresponding bounds and $b=\sum_i b_i$,
then $CwB\in L_b$, so $b\ge h+1$. Also $b\le rd$, whence
$r\ge\lceil(h+1)/d\rceil$. Summing the weight inequalities yields
\[
 (m+1-s)\left(h+1+\left\lceil\frac{h+1}{d}\right\rceil\right)
 \le t(b+r)\le |w|+1\le\lambda+1.
\]
The upper bound on $\lambda$ for $N=(m+1)n$, followed by the same
two limits as before, gives \eqref{amp:weighted}. Taking $h=\ell-1$
completes the proof.\hfill$\square$

\section{The finite bounds}\label{sec:conclusion}

\begin{proof}[Proof of Theorem~\ref{thm:main}]
The case $n=1$ follows from $W_0(S)=M_1(F)$. Let $n\ge2$.
By scalar extension we work over $K=\overline F$.
Proposition~\ref{prop:preliminary} gives
$\ell(S)<(3/\sqrt2)n+1$, in particular for every generating pair.
Thus Proposition~\ref{prop:transfer} applies with
$\alpha=3/\sqrt2$ and with every larger constant.

If $\ell(S)\le 2n-2$, the first assertion follows since $2<3/\sqrt2$.
Assume, therefore, that
\begin{equation}\label{eq:failure}
                    \ell(S)\ge 2n-1.
\end{equation}
By Proposition~\ref{prop:degree}, $3\le D\le n/2$. In particular
$D<n$, so \eqref{amp:shift} with $k=1$ gives
\[
                \ell(S)\le (3/\sqrt2)(n-2)<(3/\sqrt2)n-2.
\]
This proves \eqref{eq:main}.

To locate the possible orders in \eqref{eq:failure}, use the rational
upper estimate $3/\sqrt2<1061/500$. The choice avoids any rounding
of an irrational number. Put $d=D-1$. Since $4d\le 2n-4$, the
ceiling in \eqref{amp:weighted} at $h=2n-2$ is at least five. Hence
\[
            2n+4\le 2n-1+\left\lceil\frac{2n-1}{d}\right\rceil
                    \le\frac{1061}{500}n.
\]
Thus $61n\ge 2000$, so $n\ge33$. If $2D<n$, we can use $k=2$
in \eqref{amp:shift}, giving
\[
                 2n-1\le\frac{1061}{500}(n-3),
                 \qquad 61n\ge2683.
\]
This is impossible for $n\le43$. Consequently any failure with
$n\le43$ requires $n=2D$ and $n\ge33$. Such an order is even and
at least $34$, proving both remaining assertions.
\end{proof}

\section{Formal verification}\label{sec:formal}

The accompanying Lean~4 development proves the three upper bounds
for arbitrary fields and arbitrary generating sets. The assumption
\texttt{[NeZero n]} specifies a positive order, and
$\texttt{Algebra.adjoin}\ F\ S=\top$ expresses unital generation.
In the namespace \texttt{MatrixLength}, the definitions
\texttt{words S k} and \texttt{length S} represent $W_k(S)$ and
$\ell(S)$. The three declarations in \texttt{MatrixLength.lean} are
\begin{center}
\begin{tabular}{ll}
\hline
Hypothesis on $n$ & Declaration in \texttt{MatrixLength}\\
\hline
$n\ge1$ & \texttt{length\_le\_linear}\\
$n\le33$ & \texttt{length\_le\_of\_dim\_le\_33}\\
$n\le43$, $n$ odd & \texttt{length\_le\_of\_odd\_dim\_le\_43}\\
\hline
\end{tabular}
\end{center}

The development is organized by mathematical construction.
The modules under \texttt{Linear} and \texttt{Orbit} establish the
preliminary estimate. Those under \texttt{Degree} and
\texttt{Amplification} treat the degree restriction and the transfer
to pairs. The module \texttt{Bounds} combines the four parts.

The formal and written proofs share the main estimates. Some
intermediate arguments differ. In Proposition~\ref{prop:transition}
we used a generic singularity and a count of parameters. The formal
proof obtains the rank inequality by specializing a block construction
and realizing matrix units. The formal proof also uses rational
upper bounds for $3/\sqrt2$ and derives
$2(\ell(S)+2)^2\le 9n^2$ before passing to the real inequality.
Thus the formal verification establishes the three conclusions of
Theorem~\ref{thm:main} independently of the parameter counts in
Section~\ref{sec:action}.

The Lean sources are available at
\url{https://github.com/VorotnikovIgor/paz-linear}
and in the ancillary directory \texttt{anc}. The project uses Lean~4.36.0
and Mathlib~4.36.0. With Git and \texttt{elan} installed, run these commands in the directory
containing \texttt{lakefile.toml}.
\begin{verbatim}
lake exe cache get
lake build
lake env lean -DwarningAsError=true Check.lean
\end{verbatim}
The last command reports the axioms of each declaration and rejects
dependencies outside \texttt{propext}, \texttt{Classical.choice}
and \texttt{Quot.sound}.

\section*{Use of generative AI}
GPT-6.3 Astra generated nearly all the mathematical ideas in this paper,
wrote the Lean~4 code and drafted the manuscript. The authors periodically
suggested new lines of inquiry and steered the model away from approaches
they considered less promising.

\begingroup
\raggedright
\linespread{0.96}
\bibliographystyle{abbrv}
\bibliography{references}
\endgroup
\end{document}